\documentclass[12pt]{amsart}
\usepackage{amsmath}
\usepackage{amssymb}
\usepackage{amsfonts}
\usepackage{graphicx}
\usepackage{texdraw}
\usepackage{tikz}
\usepackage{enumitem}
\usepackage{graphpap}
\usepackage{wasysym}
\usepackage{color}
\usepackage{pxfonts}
\usepackage[T1]{fontenc}

\input txdtools

\newtheorem{thm}{Theorem}[section]

\newtheorem{lem}[thm]{Lemma}

\theoremstyle{definition}
\newtheorem{defn}[thm]{Definition}

\theoremstyle{remark}
\newtheorem{rem}{Remark}

\newtheorem{ex}{Example}

\numberwithin{equation}{section}

\newcommand{\Cov}{\operatorname{Cov}}
\newcommand{\tr}{\operatorname{tr}}

\newcommand{\Prob}{{\mathbb{P}}}
\renewcommand{\d}{\partial}
\newcommand{\dbar}{\bar{\partial}}
\newcommand{\calA}{{\mathcal A}}

\newcommand{\calO}{{\mathcal O}}
\newcommand{\calG}{{\mathcal G}}
\newcommand{\calH}{{\mathcal H}}

\newcommand{\calN}{{\mathcal N}}

\newcommand{\calF}{{\mathcal F}}

\newcommand{\bigO}{{\mathcal O}}

\newcommand{\T}{{\mathbb T}}
\newcommand{\Var}{\operatorname{Var}}
\newcommand{\1}{{\mathbf{1}}}

\newcommand{\ttn}{{\tt{n}}}
\newcommand{\tts}{{\tt{s}}}

\newcommand{\fluct}{\operatorname{fluct}}

\newcommand{\R}{{\mathbb R}}
\newcommand{\Z}{{\mathbb Z}}
\newcommand{\E}{{\mathbb E}}

\newcommand{\C}{{\mathbb C}}
\newcommand{\D}{{\mathbb D}}

\newcommand{\supp}{\operatorname{supp}}
\newcommand{\re}{\operatorname{Re}}

\newcommand{\dist}{\operatorname{dist}}

\newcommand{\eps}{{\varepsilon}}

\makeatletter
\newcommand*\bigcdot{\mathpalette\bigcdot@{.5}}
\newcommand*\bigcdot@[2]{\mathbin{\vcenter{\hbox{\scalebox{#2}{$\m@th#1\bullet$}}}}}
\makeatother

\allowdisplaybreaks

\begin{document}



\title[The edge transform]{Deformation and linear response of Coulomb systems under canonical edge transformations}

\begin{abstract}
We introduce the edge transform to study the linear response of the free energy of a two-dimensional Coulomb system to perturbations of the external potential. We prove real-analytic dependence of the edge displacement and the exterior conformal map with respect to suitable perturbations that are real-analytic in a neighbourhood of the boundary. We also establish asymptotic identities for the edge transform involving geometric quantities such as the Schwarzian derivative of the exterior conformal map. As a consequence we obtain rigorous versions of identities used by Zabrodin and Wiegmann relating to the Polyakov-Alvarez formula for the $\bigO(1)$-term in the large $n$ expansion of the free energy.
\end{abstract}

\author{Yacin Ameur}
\address{Yacin Ameur\\
Department of Mathematics\\
Lund University\\
22100 Lund, Sweden}
\email{ Yacin.Ameur@math.lu.se}

\author{Eero Saksman}
\address{Eero Saksman\\
Department of Mathematics and Statistics\\
University of Helsinki\\
P.O. Box 68, FIN-00014,
Helsinki, Finland}
\email{eero.saksman@helsinki.fi
}

\maketitle

The goal of the present note is to formulate and carefully prove a number of asymptotic identities due to  Zabrodin, Wiegmann, et al., found in their remarkable papers \cite{ZW,Z}. These formulas are related to the conjecture that the constant term in the large $n$ expansion of the free energy is given (up to a locally potential-independent constant) by the Polyakov-Alvarez formula.

We shall here focus on the part of \cite{ZW} concerned with linear response under a small perturbation of the external potential, with insistence on rigorous estimates. It is convenient to isolate and separately discuss the linear response aspect for several reasons. First, it gives rise to asymptotic geometric and potential-theoretic results that we find  to be of sufficient intrinsic interest; second, we already have several applications in view.
In particular, we defer the free-energy expansion itself to a separate publication.

\section{Introduction and main results}
\label{intro}

 After giving some background and context in Section \ref{1.1}, we introduce the edge transform in Section \ref{1.2}. The displacement of the edge is described by Theorems \ref{hand_simple}, \ref{hand}, \ref{nds}, and \ref{frock}. In Section \ref{1.3} we state
our main results on linear response, namely Theorems \ref{mth} and \ref{mth2}.

\subsection{General background} \label{1.1}

In the paper \cite{ZW}, Zabrodin and Wiegmann study the partition function
$$Z_n[Q]=\int_{\C^n}e^{-\beta H_n(z)}\, dA_n(z)$$
where \footnote{In \cite{ZW}, $H_n$ is expressed in terms of $W:=-Q/\beta$ and the ``Planck constant'' $\hbar\propto 1/n$.}
$$H_n(z)=\sum_{i\ne j}\log\frac 1 {|z_i-z_j|}+n\sum_{j=1}^n Q(z_j).$$
Here $Q$ is a suitable, real-valued confining potential function, large enough near infinity
in the sense:
$$\liminf_{|z|\to\infty}\frac {Q(z)}{2\log|z|}>1.$$
(We allow that $Q$ equals $+\infty$ in portions of the plane, but we require that $Q$ is lower semicontinuous on $\C$ and is finite on some open set.)

We write $dA_n$ for the normalized volume in $\C^n$, $dA_n=(dA)^{\otimes n}$ where $dA(z_j)=\frac 1 \pi d^2 z_j$ is the usual area measure divided by $\pi$.

Recall that the equilibrium measure with respect to an admissible potential $Q$
is the minimizer of the weighted energy functional
$$I_Q[\mu]=\iint_{\C^2} \log \frac 1 {|z-w|}\, d\mu(z)\, d\mu(w)+\int_\C Q\, d\mu$$
over compactly supported probability measures $\mu$. The equilibrium measure is denoted $\sigma=\sigma[Q]$. We write $S=\supp\sigma$ for the support and call it the \textit{droplet}.

We assume throughout that $Q$ is real-analytic and strictly subharmonic in a neighbourhood of $S$. 
Under these assumptions
Sakai's regularity theorem \cite{Sa} implies that the boundary $\d S$ consists of finitely many analytic curves, and perhaps some singular points of known types; further $\sigma$ is absolutely continuous with respect to area measure and has the structure
$$d\sigma=\Delta Q\, \1_S\, dA$$
where $\Delta=\d\dbar$ is the usual Laplacian divided by $4$.

Following Zabrodin-Wiegmann, we will henceforth assume that $S$ is simply connected \footnote{The case of more general connected droplets can be handled by simple modifications.}
and that $\d S$ is a single analytic Jordan curve.
To be precise, we also assume that $S$ equals the coincidence set $S^*$ defined below.

Our starting point is the fluctuation theorem from \cite{AHM}, which we now recall.

We assume that $\beta=1$ and let $\{z_j\}_1^n$ be a random sample from the Boltzmann-Gibbs distribution
\begin{align}\label{bogi}d\Prob_n(z)=\frac 1 {Z_n}e^{-H_n(z)}\, dA_n(z),\qquad (z\in\C^n).\end{align}

Further, we let $f\in C_0^\infty(\C)$ be a real-valued test-function (smooth, of compact support).

We will consider the linear statistics
$$\tr_n f=\sum_{j=1}^n f(z_j),\qquad \fluct_n f=\tr_n f-n\int f\, d\sigma.$$

The Poisson modification $f^S$ is the continuous function on $\hat{\C}=\C\cup\{\infty\}$ which agrees with $f$ on $S$ and which
is harmonic on $\hat{\C}\setminus S$.

As discussed in \cite{AHM1}, the operator $f\mapsto f^S$ is an orthogonal projection with respect to the scalar product in the homogeneous Sobolev space $W^{1,2}$ 
\begin{align}\label{ali}\langle f,g\rangle_\nabla:=\frac 1 4 \int_\C \nabla f\bigcdot \nabla g\, dA=\int\d f\cdot \dbar g\, dA.\end{align}

Write $\chi(z)$ for a smooth, compactly supported function such that
\begin{align}\label{xd}\chi(z)=\frac 1 2 \log \Delta Q(z)\end{align} in a neighbourhood of $S$ and write $\chi^S$ for its Poisson modification.

\begin{thm}[Cf.~\cite{AHM,AC0}] \label{tahm} Under the above assumptions, the random variables $\fluct_n f$ converge in distribution as $n\to\infty$ to a normal distribution with expectation $\rho_{\frac 1 2}(f)$ and variance $v_f$ where
\begin{align*}\rho_{\frac 12}(f)&=\int_S f\cdot \Delta \chi\,dA+\frac 1 {4\pi}\int_{\d S}f\cdot \d_{\tt{n}}(\chi^S-\chi)\, ds+\frac 1 {8\pi}\int_{\d S}\d_{\tt{n}}f\, ds,
\end{align*}
and
$$v_f=\|f^S\|_\nabla^2.$$

Here $\d_{\tt{n}}$ is differentiation in the  outward normal direction (pointing out from $S$) and $ds$ is the usual arclength measure on the boundary $\d S$. The normal derivative is taken in the exterior of the droplet.
\end{thm}

It is convenient to prove a variant of Theorem \ref{tahm} which is valid also for complex-valued functions $f(z)$.
In this context we write
$$C_n(\tr_n f,\tr_n g):=\E_n\big[(\tr_n f-\E_n(\tr_n f))(\tr_n g-\E_n(\tr_n g))\big]$$
for the ``truncated correlations''.
(When $f=g$ we write $C_n(\tr_n f)$; when $f,g$ are real-valued, we sometimes prefer to write $\Cov_n(\tr_n f,\tr_n g)$ or $\Var_n(\tr_n f)$.)

We will also write
$$\rho_0(f)=\int f\, d\sigma$$
where $\sigma$ is the equilibrium measure.

We extend the Dirichlet scalar product \eqref{ali} to a complex bilinear form. We record the following simple facts.

\begin{lem} \label{enkel} Let $f=u+iv$ and $g=\tilde{u}+i\tilde{v}$ be two suitable complex-valued functions. Then
\begin{align}\label{r1}\frac 1 4\int \nabla f\bigcdot \nabla g\, dA=\int\d f\cdot \dbar g\, dA.\end{align}
Further, the Poisson modification $f\mapsto f^S$ is a projection in the sense that
\begin{align}\label{r2}\int \nabla (f^S)\bigcdot \nabla g\, dA=\int \nabla (f^S)\bigcdot \nabla (g^S)\,dA.\end{align}
\end{lem}

\begin{proof} This is a straightforward computation:
\begin{align*}\frac 1 4\int &(\nabla u+i\nabla v)\bigcdot (\nabla \tilde{u}+i\nabla \tilde{v})\,dA\\
&=\frac 1 4 \int(\nabla u\bigcdot \nabla \tilde{u}-\nabla v\bigcdot \nabla\tilde{v})\,dA+\frac i4\int
(\nabla u\bigcdot \nabla \tilde{v}+\nabla v\bigcdot \nabla \tilde{u})\,dA\\
&=\int (\d u\dbar \tilde{u}-\d v\dbar\tilde{v})\,dA+i\int(\d u\dbar\tilde{v}+\d v\dbar\tilde{u})\,dA\\
&=\int \d(u+iv)\cdot \dbar (\tilde{u}+i\tilde{v})\,dA.\end{align*}
The proof of \eqref{r2} is similar and is omitted.
\end{proof}

We now have the following version of Theorem \ref{tahm}.

\begin{thm}[Cf. \cite{AHM,AC0}]\label{tahm2} Let $f$ be a complex-valued function obeying the conditions above. Then as $n\to\infty$
\begin{equation}\label{exp1}\E_n(\tr_n f)=n\rho_0(f)+\rho_{\frac 1 2}(f)+\bigO(n^{-\beta})\end{equation}
and
\begin{equation}\label{skurt}C_n(\tr_n f)=\frac 1 4 \int_\C \nabla f\bigcdot \nabla (f^S)\, dA+\bigO(n^{-\beta}).
\end{equation}
Here $\beta>0$ is a small constant independent of $f$.
\end{thm}

A proof can be accomplished by a straightforward adaptation of the arguments in \cite{AC0} (or \cite{AHM}); see Section \ref{wa2} for details.

\smallskip

We next recall the following generalization of Theorem \ref{tahm2}, which is straightforward adaptation of a result in \cite{AHM,AKS}, cf.~\cite{AC0} for a discussion where the notation is better adapted to our present work.

We write consistently
\begin{equation}\label{consistent}\tilde{Q}=Q-h/n\end{equation}
where $h$ is a fixed smooth real-valued function, not too large near infinity. We will write tildes ($\tilde{\E}_n$ and so on) when referring to the perturbed potential $\tilde{Q}$.

\begin{thm}\label{tahm3} Under the hypotheses of Theorem \ref{tahm2} we have as $n\to\infty$
\begin{align}\label{ali1}\tilde{\E}_n(\tr_n f)=n\tilde{\rho}_0(f)+\tilde{\rho}_{\frac 1 2}(f)+\bigO(n^{-\beta})\end{align}
where $\rho_0=\tilde{\rho}_0$ while
$$\tilde{\rho}_{\frac 1 2}(f)=\rho_{\frac 1 2}(f)+\int_\C \dbar(f^S)\cdot \d (h^S)\, dA.$$
Moreover, with $\tilde{C}_n(\tr_n f):=\tilde{\E}_n((\tr_n f)^2)-(\tilde{\E}_n\tr_n f)^2$ we have
\begin{equation}\label{qsc}\tilde{C}_n(\tr_n f)= \int_\C \dbar f^S\cdot\d f^S\, dA+\bigO(n^{-\beta}).\end{equation}
\end{thm}

The proof uses arguments found in \cite{AHM1,AHM,AKS,AC0} but requires an additional twist, since the error term in \eqref{qsc} is not obtained in those sources. A detailed and coherent proof is given in Section \ref{wa2} below.

\subsection{Main results on the edge displacement} \label{1.2}

Let $h\in C_b^2(\C)$ be real-valued and real-analytic in a neighbourhood of
$\d S$. For small real $t$ we write $\tilde{S}=S[\tilde{Q}]$ with $\tilde{Q}$ as in \eqref{consistent}.

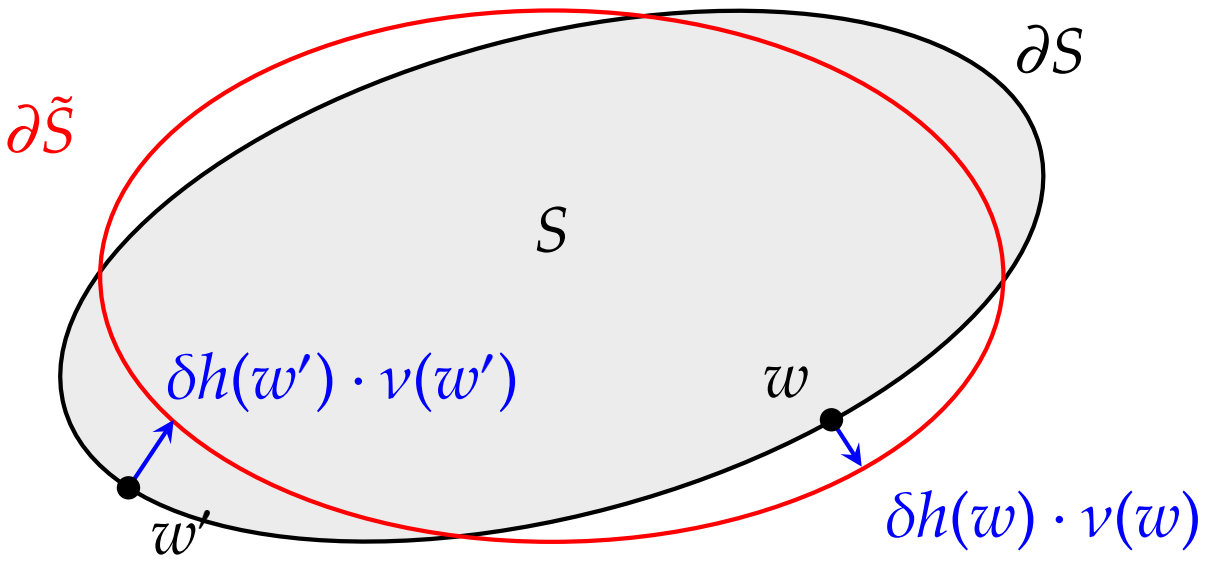
\begin{figure}[h]
	\centering
	\begin{tikzpicture}
		\draw[thick, fill=gray!15, rotate around={15:(0,0)}] (0,0) ellipse (95pt and 45pt) node[above] {$S$};
		\draw[red, thick] (0,0) ellipse (85pt and 50pt);
		\draw[-stealth, thick, blue] (1.85,-0.95) -- (2.05,-1.26) node[below right] {$\delta h(w)\cdot \nu(w)$};
		\filldraw (1.85,-0.95) circle (2pt) node[above left] {$w$};
		\draw[-stealth, thick, blue] (-2.8,-1.4) -- (-2.5,-0.95);
		\filldraw (-2.8,-1.4) circle (2pt) node[below right] {$w'$};
        \node[blue,right] at (-2.7,-0.7) {$\delta h(w')\cdot\nu(w')$};
		\node at (3.3,1.5) {$\partial S$};
		\node[red,left] at (-3,1) {$\partial\tilde S$};
	\end{tikzpicture}
	\caption{The droplet $S$ and the perturbation $\tilde{S}$. The normal displacement $\delta h\cdot \nu$ is depicted at two points $w,w'\in\d S$.}
	\label{fig:3d_perturbation}
\end{figure}

Write $\nu(z)$ for the outward unit normal at $z\in\d S$.
The normal displacement $\delta h(z)=\delta_t h(z)$ is the
real number of smallest absolute value for which
$z+\delta_t h(z)\nu(z)\in\d\tilde S$. See Figure~\ref{fig:3d_perturbation}.

The following result provides the basic analytic structure for the edge displacement caused by the perturbation $h$; the main assumption is real-analyticity near the edge. A more precise, technical version follows below.

\begin{thm}\label{hand_simple} 
There exists a number $\eta=\eta(Q,h)>0$ and an open neighbourhood $U$ of $\d S$ such that the normal displacement $\delta_t h(z)$ admits a jointly holomorphic extension in $(t,z)$ to $D(0;\eta)\times U$.
Moreover, the series expansion
$$
\delta_t h(z)=\sum_{j=1}^\infty a_j(z)t^j,\qquad (|t|<\eta,\,z\in U)
$$
converges absolutely and uniformly on compact subsets.
\end{thm}

\begin{rem}
Real-analytic dependence is well-known for classical Laplacian growth, i.e., for the evolution $\tau\mapsto S_\tau$ where $S_\tau=S[Q/\tau]$ is the $\tau$-droplet. See  
\cite[Lemma~A.1 and Remark~A.2]{C} and \cite[Theorem~6.2]{HS}. (Other related results are found in \cite[Section~2]{HW},  \cite{GrM,GTV} and references therein.) While classical Laplacian growth corresponds to taking $h$ proportional to $Q$, we here  
allow $h$ to vary independently of $Q$.
\end{rem}

We shall next formulate a more precise in terms of exterior conformal mappings, where the perturbations are quantified in terms of suitable norms. We turn to the relevant definitions.

It is convenient to consider general perturbations $Q\mapsto Q-H$, where $H$ is real-analytic near $\partial S$, and $C^2$-smooth and bounded further away.

We next fix $\lambda>0$. Write $A(\d S)=\{(z,\bar{z})\,;\, z\in\d S\}$ for the anti-diagonal over $\d S$
and consider its $\lambda$-neighbourhood in $\C^2$
\begin{equation}\label{uldef}
 U_\lambda:=\{Z=(z_1,z_2)\in\C^2\,;\, \dist(Z;A(\d S))<\lambda\}.
\end{equation}

\begin{defn} We define the real Banach space $\calH_\lambda$ to consist of all real-valued
$H\in C_b^2(\C)$ admitting a bounded holomorphic polarization
$\mathsf H$ defined on $U_\lambda$, that is,
$$
 \mathsf H(z,\bar z)=H(z),\qquad (z\in\d S).
$$
The norm is defined by
\begin{equation}\label{hrnorm}
 \|H\|_{\calH_\lambda}
 =\|H\|_{C_b^2(\C)}+\|\mathsf H\|_{H^\infty(U_\lambda)}.
\end{equation}
\end{defn}

\begin{rem}
Each real-valued function $H\in C^2_b$ which is real-analytic in a neighbourhood of $\d S$ belongs to
$\calH_\lambda$ for all sufficiently
small $\lambda>0$. Indeed, local power series give
holomorphic polarizations on balls centered at points of the anti-diagonal 
$A(\d S)$. On overlapping balls these agree, and by compactness we obtain
a polarization of the required type.
In conclusion,
$$
 \bigcup_{\lambda>0}\calH_\lambda
 =\{h\in C_b^2(\C;\R)\,;\,
       h\text{ is real-analytic near }\d S\}.
$$
\end{rem}

For a subset $D\subset\C$ we write $D_*=\hat\C\setminus\overline D$. Let $\D$ be
the unit disc and $\T=\d\D$. Write $\psi_0:\D_*\to S_*$ for the
exterior conformal map normalized by $\psi_0(\infty)=\infty$ and
$\psi_0'(\infty)>0$. It extends conformally across $\T$.
We use $\psi_0|_\T$ to parametrize the original boundary.

\begin{defn}\label{wiener}
For $r>1$ let $\calA_r$ be the Wiener algebra of continuous
complex-valued functions on $\T$ with finite norm
\begin{equation}\label{wa}
 \|u\|_r:=\sum_{k\in\Z}|\hat u(k)|\,r^{\,|k|}.
\end{equation}
Write $\calA_r^\R$ for the closed real subspace of real-valued functions.
\end{defn}

Note that the Laurent series of a given function $u\in\calA_r$ converges absolutely and uniformly
on the closed annulus $r^{-1}\leq|w|\leq r$. Thus the norm in \eqref{wa} controls the
analytic continuation to a fixed neighbourhood of the circle.

We are now prepared to formulate the following main analytic structure result on edge displacements.

\begin{thm}\label{hand}
Fix $\lambda>0$. There exist $\eps>0$ and $r>1$ such that, for
$\|H\|_{\calH_\lambda}<\eps$, the droplet $S_H=S[Q-H]$ is bounded
by a regular real-analytic Jordan curve. Its boundary can be parametrized as the normal graph
$$
 \d S_H=\{\psi_0(w)+u_H(w)\nu(\psi_0(w))\,;\, w\in\T\},
$$
where $u_H$ is uniquely determined in a fixed tubular neighbourhood
of $\d S$.
Let $\psi_H:\D_*\to(S_H)_*$ be the normalized exterior conformal map.
The map
$$
 \calG:B_{\calH_\lambda}(0,\eps)\longrightarrow\calA_r\times\calA_r^\R,
 \qquad H\longmapsto(\psi_H|_\T,u_H),
$$
is real-analytic.

For $h\in\calH_\lambda$, $t\in\R$, and $|t|\,\|h\|_{\calH_\lambda}<\eps$,
the map $(t,h)\mapsto\calG(th)$ is real-analytic. After decreasing
$\eps$ if necessary, we have
\begin{align}
 (\delta_t h)\circ(\psi_0|_\T)=u_{th}
    &=\sum_{j\geq1}t^j P_j(h),\label{mp}\\
 \psi_{th}|_\T&=\psi_0|_\T+\sum_{j\geq1}t^j R_j(h),
\end{align}
where $P_j$ and $R_j$ are continuous homogeneous polynomials 
of
degree $j$ on $\calH_\lambda$. Both series converge in the norm of $\calA_r$, with
uniform convergence for $|t|\,\|h\|_{\calH_\lambda}\leq\eps'$ for each
$0<\eps'<\eps$.
\end{thm}

The first-order term in the displacement is given by the following result.

\begin{thm} \label{nds} Suppose that $h\in C_b^2$ is real-valued and real-analytic in a
neighbourhood of $\d S$. Then the normal displacement
$\delta_t h$ obeys
$$\delta_t h(z)=t\,Dh(z)+\bigO(t^2),\qquad (z\in\d S,\qquad t\to0)$$
where $D$ is the following ``displacement operator'' \footnote{Or ``weighted Neumann's jump''.}
$$Dh(z):=-\frac {\d_\ttn (h^S-h)(z)}{4\Delta Q(z)},\qquad (z\in\d S).$$
The implied constant is uniform on $\d S$.
\end{thm}

For complex-valued functions we extend the Poisson
modification and the operator $D$ by complex linearity.
In particular, the first variation corresponding to
the real perturbation $\re h$ is given by $\re Dh$.

The formula for $Dh$ is discussed formally in
\cite[Section~4.4, equation~(4.34)]{Z}. In
Section~\ref{pertu} we derive it rigorously by linearizing the
boundary equations used in the proof of
Theorem~\ref{hand}.

\smallskip

It turns out to be natural to fix a point $p\in\C\setminus S$ and consider ``germs'' of smooth functions of the form
\begin{equation}\label{loopk}L_p(z):=2\frac {\d\check{Q}(p)-\d Q(z)}{p-z},\qquad (z\in N)\end{equation}
where $N=N(S,p)$ is a neighbourhood of $S$, small enough that $p\not\in N$. We extend the $L_p(z)$ in a suitable way to smooth and compactly supported functions on $\C$. (The exact method of extension is not important, but a convenient choice is found in Section \ref{sec1} below.)
Following \cite{ZW} we refer to $L_p(z)$ as the loop kernel rooted at the point $p$.

Above, $\check{Q}(z)$ is the obstacle function, i.e., the pointwise supremum of $s(z)$ where $s$ ranges over the set of subharmonic functions that satisfy $s\le Q$ and $s(w)\le 2\log|w|+\bigO(1)$ as $|w|\to\infty$.

It is well-known that $\check{Q}$ is $C^{1,1}$-smooth on $\C$ and that the coincidence set
$$S^*:=\{Q=\check{Q}\}$$
is compact and contains the droplet $S$. Moreover
\begin{equation}\label{eq:robin}
\check{Q}(z)=-2U^\sigma(z)+\gamma,
\end{equation}
where $U^\mu(z)=\int_\C\log \frac 1 {|z-w|}\, d\mu(w)$ is the logarithmic potential and $\gamma$ is a suitable (Robin's) constant. In particular $\check{Q}$ is harmonic on $\C\setminus S$ and $\d\check{Q}$ is analytic there.

In the following we assume that
$S=S^*.$

We note the following lemma; the proof is immediate.

\begin{lem} \label{sprop} The Poisson modification
$$L_p^S(z)=2\frac {\d\check{Q}(z)-\d\check{Q}(p)}{z-p}$$
is analytic in $\hat{\C}\setminus S$ and vanishes at $\infty$.
\end{lem}

Our next result shows that normal displacements
corresponding to loop kernels, rooted at points in the exterior, form a natural ``basis'', from which virtually any reasonable displacement can be obtained by taking linear combinations and passing to real parts. The fact that these kernels are also real-analytic in a neighbourhood of the droplet makes them particularly tractable.

\begin{thm} \label{frock} For all $p\in\C\setminus S$ we have
$$DL_p(z)=-\overline{\nu(z)}\frac 1{p-z},\qquad (z\in\d S)$$
where $\nu(z)$ is the exterior unit normal to $\d S$ at $z$.
\end{thm}

\begin{proof} By Lemma \ref{sprop} we have (for $z$ in a neighbourhood of $S$)
$$L_p^S(z)-L_p(z)=2\frac {\d(Q-\check{Q})(z)}{p-z}.$$
Let $\d_\tts$ denote differentiation with respect to arclength along $\d S$, oriented in the positive sense. Recall the formulas
(e.g. \cite{A,ZW})
\begin{equation}\label{recf}\d_\ttn=\nu \d+\bar{\nu}\dbar,\qquad \d_\tts=i\nu\d-i\bar{\nu}\dbar.\end{equation}

Since $Q-\check{Q}=\d(Q-\check{Q})=0$ along $\d S$ we obtain
\begin{align*}\d_\ttn\frac {\d(Q-\check{Q})(z)}{p-z}&=(\d_\ttn+i\d_\tts)\frac {\d(Q-\check{Q})(z)}{p-z}\\
&=2\overline{\nu(z)}\dbar_z\frac {\d(Q-\check{Q})(z)}{p-z}\\
&=2\overline{\nu(z)}\frac {\Delta Q(z)}{p-z},\qquad (z\in\d S).
\end{align*}
The proof is complete.
\end{proof}

It follows that if $h(z)$ is a linear combination of loop kernels rooted at points $p_1,\ldots,p_k\in\C\setminus S$
\begin{equation}\label{cune}h(z)=c_1L_{p_1}(z)+\cdots +c_kL_{p_k}(z)\end{equation}
then
$$D h(z)=-\overline{\nu(z)}\sum_{j=1}^k\frac {c_j}{p_j-z}.$$
Also $D\re h(z)=\re Dh(z)$.

\begin{lem}\label{le:density}
The functions $D\re h$, where $h$ ranges over the finite complex linear
combinations of loop kernels, are dense in the real Banach space
$C(\partial S;\R)$.
\end{lem}

\begin{proof}
Let $g$ be a given continuous real-valued function on $\d S$; we may assume that
$g$ is smooth. We claim that there exists a continuous function $a(z)$ on $S$, holomorphic on the interior of $S$, such that, if $a=u+iv$, $\nu=\nu_1+i\nu_2$,
\begin{equation}\label{density-RH}
-\re(\overline{\nu(z)} a(z))=-(\nu_1u+\nu_2v)(z)=g(z)
\qquad z\in \partial S.
\end{equation}
Indeed, \eqref{density-RH} is a scalar Hilbert boundary-value problem with
coefficient $\nu(z)$, of index one, and the existence of a solution $a(z)$ follows from e.g.~ \cite[Section 29.2, pp 221-223]{Gak}, cf.~also \cite[pp. 86-112]{Mu}.

It remains to approximate $a(z)$ by linear combinations of Cauchy
kernels with poles outside $S$. For this we pick $\eps>0$ and write $\|f\|_S=\sup_{z\in S}|f(z)|$.
Since $\C\setminus S$ is connected,
Mergelyan's theorem gives a polynomial $p(z)$ such that $\|p-a\|_S<\eps/2$.
 By Cauchy's theorem,
$$p(z)=\frac{1}{2\pi i}\oint_\Gamma\frac{p(w)}{w-z}\,dw,
\qquad z\in S,$$
where $\Gamma\subset\C\setminus S$ is a smooth
Jordan curve surrounding $S$.
Approximating the integral by Riemann sums, we 
obtain a rational function
$$r(z)=\sum_{j=1}^m\frac{c_j}{w_j-z},
\qquad (w_j\in\Gamma),$$
such that $\|r-a\|_S<\eps$.
With $h=\sum_{j=1}^m c_jL_{w_j}$, Theorem~\ref{frock} gives
$$D\re h(z)=-\re(\overline{\nu(z)} r(z))\qquad z\in \d S.$$
Combining with \eqref{density-RH}, we obtain
$\|D\re h-g\|_{\d S}
\leq \|r-a\|_{\d S}<\eps.$
\end{proof}

 Let $h(z)$ be a smooth complex-valued function which vanishes at infinity and consider the generalized partition function
$$Z_n[Q-th/n]:=\int_{\C^n}\prod_{i<j}|z_i-z_j|^2\prod_{j=1}^n e^{-nQ(z_j)+th(z_j)}\,dA(z_j),\qquad (t\in\R).$$
It is easy to see that (with the principal branch of the logarithm)
$$\frac d {dt}\log Z_n[Q-th/n]\bigg|_{t=0}=\E_n(\tr_n h).$$

\begin{defn} We define the edge transform to be the mapping $$L_p\mapsto \E_n(\tr_n L_p)$$
extended by linearity to the complex linear span of $\{L_p\,;\, p\in\C\setminus S\}$.
\end{defn}

\begin{ex} Consider the Ginibre ensemble, $Q(z)=|z|^2$. It is easy to see that the obstacle function satisfies
$$\check{Q}(z)=1+2\log|z|,\qquad (|z|\ge 1),$$
so, for $|p|>1$ and $z$ near the unit circle
$$L_p(z)=2\frac {\bar{z}-1/p}{z-p}$$
whence
$$L_p^S(z)=2\frac {1/z-1/p}{z-p}=-\frac 2 {zp},\qquad (|z|\ge 1).$$
It follows that, for $z$ in an exterior neighbourhood of $\T$
$$L_p^S(z)-L_p(z)=2\frac{\bar{z}-1/z}{p-z},$$
so that, for $z=e^{i\theta}$
$$\d_\ttn (L_p^S-L_p)(z)=2e^{-i\theta}\frac \d {\d r}\frac {r-r^{-1}}{p-re^{i\theta}}\bigg|_{r=1+}=4e^{-i\theta} \frac 1{p-z},$$
in accordance with Theorem \ref{frock}. This example shows that the boundary values of the loop kernels $L_p(z)$ may span a small space, yet, as we know,  the real and imaginary parts of the corresponding normal displacements span a dense subspace of $C(\d S;\R)$.
\end{ex}

\subsection{Main results on asymptotic expansions}
 \label{1.3}

Let $w:S_*\to\D_*$ be the exterior conformal map, normalized by $w(\infty)=\infty$ and $w'(\infty)>0$.
We denote its
Schwarzian derivative evaluated at $p$ by
$$\{w;p\}:=\frac {w'''(p)}{w'(p)}-\frac 3 2 \bigg(\frac {w''(p)}{w'(p)}\bigg)^2.$$

We have the following main result, which appears in a less precise, implicit form in \cite{ZW}. The rigorous proof is new.

\begin{thm} \label{mth} There is a constant $\beta>0$ such that, as $n\to\infty$,
\begin{align}\label{oterm}\E_n(\tr_n L_p)=n\rho_0(L_p)+\rho_{\frac 1 2}(L_p)
+n^{-1}\rho_1(L_p)+\bigO(n^{-1-\beta})\end{align}
for all $p\in\C\setminus S$. 
Moreover the functionals $\rho_0(f)$ and $\rho_{\frac 1 2}(f)$ from Theorem \ref{tahm} satisfy
\begin{align*}\rho_0(L_p)&=(\d\check{Q}(p))^2,\qquad
\rho_{\frac 1 2}(L_p)=\d^2 \check{Q}(p),
\end{align*}
while $\rho_1(f)$ is a functional defined on the linear span of loop kernels by
\begin{align}\label{r1d}
\rho_1(L_p)&=-\frac 1 6 \{w;p\}-(\d\chi^S(p))^2+ \d^2 \chi^S(p).
\end{align}
Here $\chi(z)$ is given in \eqref{xd}; the $\bigO$-constant in \eqref{oterm} is uniform for $p$ in any given compact subset of $\C\setminus S$.
\end{thm}

\smallskip

We turn to a generalization, in which we denote
$$k_p(z):=\frac 1 {p-z},\qquad (z\in N)$$
the Cauchy kernel rooted at a point $p\in\C\setminus S$. We choose the neighbourhood $N=N(S,p)$ of $S$ as in the definition of $L_p$ (small enough that $p\not\in N$) and extend $k_p$ to a smooth compactly supported function on $\C$ in a suitable way. (Again, see Section \ref{sec1} for related details.)

\begin{thm} \label{mth2}
Fix a real-valued function $h\in C_0^\infty(\C)$, and let
$\tilde{\E}_n$ denote expectation with respect to the potential
$\tilde Q=Q-h/n$. For each $p\in\C\setminus S$ we have, as
$n\to\infty$,
\begin{align}\label{pert-expansion}
\tilde{\E}_n(\tr_n L_p)
  =n\rho_0(L_p)+\tilde\rho_{\frac12}(L_p)
   +n^{-1}\tilde\rho_1(L_p)+\bigO(n^{-1-\beta}),
\end{align}
for some $\beta>0$, where
\begin{align}\label{sku2}
\tilde\rho_{\frac12}(L_p)
 &=\rho_{\frac12}(L_p)-2\rho_0(k_p\cdot\d h)
   =\d^2\check Q(p)-2\rho_0(k_p\cdot\d h),
\end{align}
while
\begin{align}\label{pert-one}
\tilde\rho_1(L_p)
 &=-\frac16\{w;p\}
   -\big(\d(\chi^S-h^S)(p)\big)^2
   +\d^2(\chi^S-h^S)(p)
   -2\tilde\rho_{\frac12}(k_p\cdot\d h).
\end{align}
The implied constant in \eqref{pert-expansion} is uniform for
$p$ in any compact subset of $\C\setminus S$.
\end{thm}

\begin{ex} Let us take
$$h(z):=4\re[\d\check{Q}(p)\cdot z]-2Q(z)$$
for $z$ in a neighbourhood of the droplet and extend to a smooth and compactly supported function on $\C$. Then
$$k_p\cdot \d h=L_p$$
in a neighbourhood of the droplet. It is shown below that
$$\tilde{\rho}_{\frac 1 2}(L_p)=\rho_{\frac 1 2}(L_p)-2\rho_0(L_p)=\d^2\check{Q}(p)-2(\d\check{Q}(p))^2;$$
see equations \eqref{sku1} and \eqref{sku2}. Thus
\begin{align*}
\tilde{\rho}_1(L_p)
&=-\frac 1 6\{w;p\}
-\big(\d(\chi^S-h^S)(p)\big)^2
+\d^2(\chi^S-h^S)(p)\\
&\qquad -2\d^2\check{Q}(p)+4(\d\check{Q}(p))^2.
\end{align*}
\end{ex}

\subsection{Comments} In \cite{ZW}, Zabrodin and Wiegmann employ variational techniques and the results in the above theorems to predict a formula for the constant term in the large $n$ expansion of the free energy $\log Z_n$; we plan to return to this topic in a separate publication.

In principle our analysis works unchanged at an arbitrary inverse temperature $\beta>0$
provided that one can prove suitable formulas for expectations of fluctuations. Using obvious notation (e.g. see \cite{AT}) it is conjectured in \cite{ZW} that
\begin{equation}\label{volley}\lim_{n\to\infty}\E_{n,\beta}\fluct_n f=(\frac 2 \beta-1)\rho_{\frac 1 2}(f),\end{equation}
where we follow \cite{ZW} and denote by $\beta=1$ the determinantal case (which is often denoted $\beta=2$). If one accepts \eqref{volley} and a similar formula for perturbed potentials, our analysis carries through for general $\beta$.

\subsection{Plan of this paper} In Section \ref{sec1} we prove preliminary estimates for truncated correlations of the field and the current.  Our derivations
rely on estimates from \cite{AHM} giving the limiting expectation and variance of fluctuations of smooth linear statistics. In Section \ref{wa1} we prove Theorem \ref{mth} by leveraging the preliminary estimates using a version of the holomorphic Ward identity and the iterative procedure in \cite{ZW}.  In Section \ref{analyticdep} we prove Theorem \ref{hand_simple} and Theorem \ref{hand} on real-analytic dependence of the edge perturbation, and in Section \ref{pertu} we prove Theorem \ref{nds} on edge displacements. In Section~\ref{wa2} we deduce Theorems~\ref{tahm2} and \ref{tahm3} from the estimates in \cite{AHM,AKS} and combine them with the perturbed Ward identity to prove Theorem~\ref{mth2}.

\section{Field approximations} \label{sec1}

Fix a point $p\in\C\setminus S$. We will write
$$\hat{\ell}_p(z):=2\log\frac 1 {|p-z|},\qquad \hat{k}_p(z):=\d_z\hat\ell_p(z)=\frac 1 {p-z}$$
for the logarithmic and the Cauchy kernels, respectively. We refer to the random functions
$$p\mapsto \tr_n\hat{\ell}_p,\qquad p\mapsto \tr_n \hat{k}_p$$
as the ``field'' and the ``current'', respectively.

Note that neither $\hat{\ell}_p$ nor $\hat{k}_p$ belong to the Sobolev class $W^{1,2}(\C)$ since $\hat{k}_p(z)$ is not square-integrable with respect to area near $z=p$. However, this problem is easily circumvented since the functions are smooth in a neighbourhood of the droplet, and may be modified to smooth functions on $\C$ in different ways.

To be more precise, fix $\eta>0$ and denote the
$\eta$-neighbourhood of the droplet by
$$N(S;\eta):=S+D(0;\eta).$$
For $\eps<\eta/2$, and $z\in N(S;\eta)$, we can (for example) convolve with a suitable radially symmetric mollifier $f_0(w)$ supported in the unit disc, 
$$\ell_{p}(z)=(\hat{\ell}_p*f_0)_\eps(z):=\chi_\eta(z)\cdot \eps^{-2}\int  \hat{\ell}_p(z-w)f_0(w/\eps)\, dA(w),$$ 
where $\chi_\eta(z)$ is a suitable smooth function which equals one on $N(S;\eta/2)$ and zero off of $N(S;\eta)$. This procedure ensures appropriate bounds on the derivatives, in terms of powers of $1/\dist(p,S)$, that are useful below.

We fix the corresponding regularized Cauchy kernel by
\begin{equation}\label{eq:kp}
k_p(z):=\d_z\ell_p(z).
\end{equation}

\smallskip

Note that $\ell_p^S=\hat{\ell}_{p}^S$ whence Theorem \ref{tahm} implies that $\fluct_n \ell_p$ converges in distribution, as $n\to\infty$, to a normal distribution with mean $\rho_{\frac 1 2}(\ell_p)$ and variance $\|\ell_{p}^S\|_\nabla^2$.

Recall that $w(z)$ denotes the exterior conformal map and write
\begin{align}\label{thegre}G(z,p)=\log \left|\frac {w(z)\overline{w(p)}-1}{w(z)-w(p)}\right|,\qquad (z\in \C\setminus S)\end{align}
for the Green's function with respect to $U=\hat{\C}\setminus S$ with pole at $p$. 
Thus
$$G(z,p)= \log \frac 1 {|z-p|}+u(z,p),$$
where $z\mapsto u(z,p)$ is harmonic.

Also let $G(z,\infty)=\log|w(z)|$ be the Green's function with pole at $\infty$, and write
$$\log (1/c(S))=\lim_{z\to\infty}(G(z,\infty)-\log|z|)$$
where $c(S)$ is the capacity of the droplet $S$.

By the variance part of Theorem \ref{tahm},
\begin{align}\label{v1}\Var_n\tr_n \ell_{p}\to \frac 1 4\int_\C\nabla\ell_p^S\bigcdot \nabla\ell_p\, dA,\qquad (n\to\infty),\end{align}
where $\ell_p^S$ is the Poisson modification.
We claim that
\begin{equation}\label{fo}\int_\C\nabla\ell_p^S\bigcdot \nabla\ell_q\, dA=\int_\C\nabla\ell_p^S\bigcdot \nabla \hat\ell_q\, dA.\end{equation}

To prove this, note that since
$f\mapsto f^S$ is an orthogonal projection with respect to the
Dirichlet inner product and $\ell_p^S=\hat\ell_p^S$, we have, for
$p,q\in\C\setminus N(S;2\eta)$ with $p\ne q$,
$$\int_\C\nabla\ell_p^S\bigcdot\nabla\ell_q\,dA
=\int_\C\nabla\ell_p^S\bigcdot\nabla r_{q,k}\,dA,$$
whenever $r_{q,k}$ has finite Dirichlet norm and agrees with
$\hat\ell_q$ near $S$. Taking $r_{q,k}=(\hat{\ell}_q*f_0)_{\eps_k}$ where $\eps_k\to 0$
we ensure that $r_{q,k}=\hat\ell_q$ near $S$ and
\begin{equation}\label{conv0}\int_\C\nabla\ell_p^S\bigcdot\nabla r_{q,k}\,dA
 \to
 \int_\C\nabla\ell_p^S\bigcdot\nabla\hat\ell_q\,dA.\end{equation}
Indeed, $\nabla\ell_p^S$ is bounded near $q$, while
$|\nabla\hat\ell_q(z)|=\bigO(|z-q|^{-1})$ as $z\to q$ and
$\nabla\ell_p^S(z)=\bigO(|z|^{-2})$ as $z\to\infty$. This justifies \eqref{conv0} and proves \eqref{fo}.

\smallskip

We next compute the scalar product in \eqref{fo} explicitly.

\begin{lem} \label{Dir_ip} If $p,q\in\C\setminus S$ then
\begin{equation}\label{dir1}\frac 1 4\int_\C\nabla\ell_p^S\bigcdot \nabla\ell_q\, dA=\ell_p^S(q)-\ell_p^S(\infty).\end{equation}
Moreover,
\begin{equation}\label{gre1}\frac 1 2\ell_p^S(z)=\log \frac 1 {|z-p|}+G(z,\infty)-G(z,p).\end{equation}
\end{lem}

\begin{proof} By Green's formula and \eqref{fo}, we have
\begin{align*}\frac 1 4\int\nabla\ell_p^S\bigcdot\nabla \hat{\ell}_q\,dA&=-\lim_{R\to\infty}\int_{|z|\le R}(\ell_p^S(z)-\ell_p^S(\infty))\Delta\hat{\ell}_q(z)\, dA(z)\\
&=\ell_p^S(q)-\ell_p^S(\infty).
\end{align*}
(Note that the constant $-\ell_p^S(\infty)$ was added in order to make the contribution from the boundary circle $|z|=R$ converge to zero as $R\to\infty$.)

To verify \eqref{gre1} note that the function
$$\log\frac 1 {|z-p|}-\frac 1 2 \ell_p^S(z)+G(z,\infty)$$
vanishes along $\d S$ and is harmonic on $U$ except for the logarithmic singularity at $p$ so it must equal $G(z,p)$. We have shown that
$$\frac 1 2 \ell_p^S(z)=\log \frac 1 {|z-p|}+G(z,\infty)-G(z,p),$$
and \eqref{gre1} follows. (Cf.~also \cite{ZW,Z}).
\end{proof}

We obtain the following result (cf.~also \cite[eq (4.22)]{ZW}).

\begin{thm} \label{base} Suppose $p,q\in \C\setminus S$ and $p\ne q$. Then as $n\to\infty$
\begin{equation}\begin{aligned}\label{eq:ell-integral}
\Cov_n(\tr_n\ell_p,\tr_n\ell_q)&\to \frac14\int_\C\nabla\ell_p^S\bigcdot\nabla\ell_q^S\,dA\\
&=2\log\frac1{|p-q|}-2G(p,q)\\
&\qquad+2G(p,\infty)+2G(q,\infty)+2\log c(S).
\end{aligned}
\end{equation}
In particular
\begin{align}\label{varlp}\Var_n\tr_n\ell_p\to -2u(p,p)+4G(p,\infty)+2\log c(S)\end{align}
where $$u(p,p)=\lim_{z\to p} (G(z,p)-\log\frac 1 {|z-p|})$$
is the log-conformal radius.
\end{thm}

We next turn to the correction term $\rho_{\frac 1 2}(\ell_p)$ in the expectation part of Theorem \ref{tahm2}
which asserts that
$$\E_n(\tr_n \ell_p)=n\rho_0(\ell_p)+\rho_{\frac 1 2}(\ell_p)+\bigO(n^{-\beta}),\qquad (n\to\infty),$$
where $\rho_0(f)=\int f\, d\sigma$. Recall the function $\chi^S(z)$, the Poisson modification of $\chi(z)$ defined in \eqref{xd} above.

\begin{lem}\label{elp} For $p\in\C\setminus S$ we have
\begin{equation}\label{vuo}\rho_{\frac 1 2}(\ell_p)=\chi^S(\infty)-\chi^S(p)\end{equation}
and
\begin{equation}\label{gga}\rho_{\frac 1 2}(k_p)=\d\chi^S(p).\end{equation}
\end{lem}

\begin{proof} The distribution $\rho_{\frac 1 2}$ in Theorem \ref{tahm} can be written (cf.~\cite{AHM})
$$\rho_{\frac 1 2}=\Delta (\frac 1 2\1_S+\chi^S)\, dA.$$
If $p\in\C\setminus S$ one easily verifies that $\rho_{\frac 1 2}(\ell_p)=-\chi^S(p)+\chi^S(\infty)$. This proves \eqref{vuo}.
The identity \eqref{gga} follows by taking a $\d/\d p$-derivative of \eqref{vuo}, since $k_p(z)=-\d_p\ell_p(z)$ for all $z$ in a neighbourhood of $S$.
\end{proof}

Having defined regularized kernels $\ell_p$ and $k_p$, we define loop kernels $L_p(z)$ by
\begin{equation}L_p(z):=2(\d\check{Q}(p)-\d Q(z))\cdot k_p(z).\end{equation}

\begin{lem}\label{loopid}
We have the identities
\begin{align}\rho_0(L_p)=2\rho_0(k_p)^2-2\rho_0(k_p\cdot \d Q)
\end{align}
and
$$\rho_\frac 1 2 (L_p)=2\rho_0(k_p)\rho_{\frac 1 2}(k_p)-2\rho_{\frac 1 2}(k_p\cdot\d Q).$$
Further, $\rho_0(k_p)=\d\check{Q}(p)$ and $\rho_{\frac 1 2}(k_p)=\d\chi^S(p)$.
\end{lem}
Above we made use of \eqref{eq:robin}.

\begin{lem}\label{vaba} As $n\to\infty$ we have
$$C_n( \tr_n k_p)= \frac 1 6\{w;p\}+\bigO(n^{-\beta}),$$
where $\beta>0$ and $\{w;p\}$
is the Schwarzian derivative of the exterior conformal map $w(z)$.
\end{lem}

\begin{proof}
By Theorem \ref{tahm2} and the polarization identity, we have, locally uniformly for $p,q\in\C\setminus S$ with $p\ne q$,
\begin{align}\nonumber C_n( \tr_n &k_p,\tr_nk_q)= \frac 1 4\int_\C\nabla k_p^S\bigcdot\nabla k_q^S\,dA+\bigO(n^{-\beta}).
\end{align}
On the other hand $k_p=-\partial_p\ell_p$ near $S$, and $k_p^S=-\d_p \ell_p^S$. 
When $p$ and $q$ range over compact subsets of $\C\setminus S$
away from the diagonal, the functions $\ell_p^S,k_p^S,\ell_q^S,k_q^S$ have suitable bounds, allowing us to differentiate under the integral sign
and apply \eqref{eq:ell-integral} to obtain
\begin{equation*}
\begin{aligned}
\frac 1 4 \int_\C\nabla k_p^S\bigcdot\nabla k_q^S\,dA& =\partial_p\partial_q \left(\frac 1 4 \int_\C\nabla \ell_p^S\bigcdot\nabla \ell_q^S\,dA\right)
\\
&=2\partial_p\partial_q\left(\log\frac1{|p-q|}-G(p,q)\right).
\end{aligned}
\end{equation*}
 Letting $q\to p$ it follows that
$$\frac 1 4 \int_\C\nabla k_{p}^S\bigcdot \nabla k_p^S\,dA= 2\lim_{q\to p}\d_p\d_q\big(\log\frac 1 {|p-q|}-G(p,q)\big).$$
It is well known and straightforward to show that the right hand side equals $\frac 1 6\{w;p\}$, see e.g. \cite{BS,WZ}.
\end{proof}

\section{The holomorphic Ward identity} \label{wa1}

We now prove Theorem \ref{mth}. For this, we will use a suitably regularized variant of the holomorphic Ward identity from \cite{ZW} to leverage the estimates for the expectation and second cumulant of the random variables $\tr_n L_p$ obtained in Lemma \ref{loopid}.

First, we define a linear functional $\rho_*(f)$ by
\begin{align}\label{preld}\rho_*(f):=n\big[\E_n(\tr_n f)-n\rho_0(f)-\rho_{\frac 1 2}(f)\big]\end{align}
where $n$ is fixed and $f$ is a smooth, compactly supported function. The large $n$-expansion implicitly assumed in \cite{ZW} can be stated as $\rho_*=\rho_1+n^{-1}\rho_{\frac 3 2}+\cdots$. (The higher correction terms beyond $\rho_1$, i.e., $\rho_{\frac 3 2},\rho_2,\cdots$ are believed to be local, and probably of lesser importance. We thank P. Wiegmann for this remark.)

\smallskip

Our goal is to prove the existence of a suitable limit $\rho_1(f)=\lim_{n\to\infty}\rho_*(f)$ when $f$ belongs to the linear span of the loop kernels $L_p$, $p\in\C\setminus S$.

Theorem \ref{tahm2} implies the a priori estimate
$$n^{-1}\rho_*(f)=\bigO(n^{-\beta}),\qquad (n\to\infty),$$
where $\beta>0$ is a constant independent of $f$.

Next we recall the distributional Ward identity from \cite{AHM,AC0}, which states that for all suitable complex-valued test functions $\psi$,
\begin{equation}\label{wd1}\E_n[W_n(\psi)]=0\end{equation}
where $W_n[\psi]$ is the random variable
$$W_n[\psi]:=\frac 1 2\sum_{i\ne j}\frac {\psi(z_i)-\psi(z_j)}{z_i-z_j}-n\sum_{j=1}^n \psi(z_j)\d Q(z_j)+\sum_{j=1}^n\d\psi(z_j).$$
Here $\{z_j\}_1^n$ is a random sample from \eqref{bogi}. 

Next fix $p\not\in S$ and a number $\eta>0$ with $0<\eta<\frac 1 2\dist(p;S)$, such that
$k_p(z)=\hat{k}_p(z)=\frac 1 {p-z}$ when $z\in N:=N(S;\eta)$. Then for $i\ne j$
$$k_p(z_i)k_p(z_j)=\frac {k_p(z_i)-k_p(z_j)}{z_i-z_j},\qquad \text{if}\quad \{z_i,z_j\}\subset N,$$
and $$-\d_p k_p(z_j)=\d k_p(z_j)=k_p(z_j)^2,\qquad \text{if}\quad z_j\in N.$$

On the other hand the event that some particle falls in $\C\setminus N$ has exponentially small probability
\begin{equation}\label{exps}\Prob_n\big(\{\{z_j\}_1^n\cap (\C\setminus N)\ne \emptyset\}\big)\le e^{-cn}
\end{equation}
where $c$ is some sufficiently small positive constant depending on $N$, cf.~e.g.~\cite{A2}.

We thus obtain from Ward's identity \eqref{wd1} the following version
\begin{align}\label{wd2}\frac 1 2\E_n((\tr_n k_p)^2)-\frac 1 2 \d_p\E_n(\tr_n k_p)-n\E_n(\tr_n(k_p\cdot\d Q))=\bigO(e^{-cn}).
\end{align}

The identity \eqref{wd2} can be seen as a regularized version of a formal holomorphic Ward identity used in papers such as \cite{ZW,Z}.

Using Lemma \ref{vaba} in \eqref{wd2} and rearranging gives
\begin{align}\label{wd3}\frac 1 {6}\{w;p\}+(\E_n \tr_n k_p)^2-\d_p\E_n(\tr_n k_p)-2n\E_n(\tr_n(k_p\cdot\d Q))=\bigO(n^{-\beta}).
\end{align}

Setting $f=k_p$ in \eqref{preld} we obtain $$\E_n(\tr_n k_p)=n\rho_0(k_p)+\rho_{\frac 1 2}(k_p)+n^{-1}\rho_*(k_p)$$
and with $f=k_p\cdot \d Q$
$$n\E_n\tr_n (k_p\cdot \d Q)=n^2\rho_0(k_p\cdot \d Q)+n\rho_{\frac 1 2}(k_p\cdot\d Q)+
\rho_*(k_p\cdot \d Q).$$
(The remainders arising from the square and the $p$-derivative are $\bigO(n^{-\beta})$ after decreasing $\beta>0$ if necessary. Indeed, Theorem \ref{tahm2} gives $\rho_*(k_p)=\bigO(n^{1-\beta})$ locally uniformly in $p$, and Cauchy's estimate gives the same bound for $\d_p\rho_*(k_p)$.) 

Inserting these identities in \eqref{wd3} we obtain
\begin{equation}\label{bast}
\begin{aligned}n^2((\rho_0(k_p))^2&-2\rho_0(k_p\cdot \d Q))+n(2\rho_0(k_p)\rho_{\frac 1 2}(k_p)
-\d_p\rho_0(k_p)\\
&-2
\rho_{\frac 1 2}(k_p\cdot \d Q))
+\frac 1 {6}\{w;p\}+(\rho_{\frac 1 2}(k_p))^2+2\rho_0(k_p)\rho_*(k_p)\\
&\qquad\qquad-\d_p\rho_{\frac 1 2}(k_p)-2\rho_*(k_p\cdot \d Q)=\bigO(n^{-\beta}).
\end{aligned}
\end{equation}

Next recall the definition of the regularized loop kernel rooted at $p$
$$L_p(z):=2(\d\check{Q}(p)-\d Q(z))k_p(z).$$

Using linearity of the functional $\rho_*$ in \eqref{preld} we have
$$
\rho_*(L_p)=2\rho_0(k_p)\rho_*(k_p)-2\rho_*(k_p\cdot\d Q).$$
Also recalling Lemma \ref{loopid}
we now rewrite \eqref{bast} as
\begin{equation}
\begin{aligned}\label{churn}n^2 &(\rho_0(L_p)-(\d\check{Q}(p))^2)+n(\rho_{\frac 1 2}(L_p)-\d^2\check{Q}(p))
\\
&+\frac 1 6\{w;p\}+(\d\chi^S(p))^2-\d^2\chi^S(p)+\rho_{*}(L_p)=\bigO(n^{-\beta}). \end{aligned}
\end{equation}

Since $\rho_*(L_p)=\bigO(n^{1-\beta})$, dividing \eqref{churn} first by $n^2$ and then, after inserting the resulting identity, by $n$, and letting $n\to\infty$, gives the first two identities below. Substitution back into \eqref{churn} gives the third
\begin{equation}\label{sku1}\begin{cases}\rho_0(L_p)&=(\d\check{Q}(p))^2\\
\rho_{\frac 1 2}(L_p)&=\d^2\check{Q}(p)\\
\rho_*(L_p)
&=-\frac 1 6 \{w;p\}-(\d\chi^S(p))^2+\d^2\chi^S(p)+\bigO(n^{-\beta})\end{cases}.\end{equation}
In particular $$\rho_*(L_p)=\rho_1(L_p)+\bigO(n^{-\beta})$$ where $\rho_1$ is the functional  defined in Theorem \ref{mth}. q.e.d.

\section{Real-analytic structure of the edge displacements}\label{analyticdep}

In this section we prove Theorem \ref{hand} as well as the simplified version Theorem \ref{hand_simple}. The proof below is somewhat involved; it is convenient to break it down into suitable chunks.

\smallskip
To start, we
fix $\lambda>0$ and a suitable perturbation $H$ and set $Q_H=Q-H$. 
We shall write $f_0=\psi_0:\D_*\to S_*$ for the 
exterior conformal map.

We will construct a conformal map $f_H$ by simultaneously solving two
boundary equations with the aid of the real-analytic
implicit function theorem in Banach spaces. The
droplet is then identified by Frostman's equilibrium conditions.

\subsubsection*{The boundary equations.}
We shall work with the Wiener algebra $\calA_r$ given in Definition \ref{wiener}. Here the parameter $r>1$ is fixed
sufficiently close to one; its precise value may be somewhat decreased
in the course of the proof.

Let $X_r$ be the closed real subspace of
$\calA_r$ consisting of functions of the form
\begin{equation}\label{frep}
 f(w)=aw+b+\sum_{j\geq1}c_j w^{-j},\qquad r^{-1}\le |w|\le r,
\end{equation}
where $a$ is a real constant.

We identify each $f\in X_r$ with its holomorphic extension to
$|w|>r^{-1}$, and we write
$f^*(w)=\overline{f(1/\bar w)}$. 
The reflection $f\mapsto f^*$ is a real-linear
isometry of $\calA_r$ and agrees with complex conjugation on $\T$.

Now fix an element $f$ close enough to $f_0$ in $X_r$. Then $a>0$ in \eqref{frep} and an elementary argument shows that the restriction $f|_\T$ is a
positively oriented embedding.

Let $E(f)$ be the closed Jordan domain bounded
by $f(\T)$. By 
the  argument principle, 
 $f$ maps $\D_*$ conformally onto the exterior domain $E(f)_*$.
For $f$ close enough to $f_0$, $E(f)$ lies in a fixed neighbourhood
of $S$ where $Q$ is real-analytic and $\Delta Q$ is bounded below
by a positive constant.

We now fix a holomorphic polarization $\mathsf Q$ of $Q$, defined on a
neighbourhood $\calN$ of the anti-diagonal $A(\d S)$ over $\d S$. Likewise, for $H\in\calH_\lambda$ where $\lambda>0$ is arbitrary but fixed, we
let $\mathsf H$ denote its polarization defined on $U_\lambda$ (see \eqref{uldef}).
Since $(f_0,f_0^*)(\T)=A(\d S)$, we may choose $1<r<R$
sufficiently close to $1$, such that $(f_0,f_0^*)$ maps the
closed annulus $R^{-1}\leq|w|\leq R$ into
$\calN\cap U_\lambda$.  

With $f$ as above we now denote
\begin{align*}
q_{H,f}(w)
:&=\bigl[\partial_1(\mathsf Q-\mathsf H)\bigr]
       (f(w),f^*(w)).
\end{align*}
(Here and in what follows, $\d_j$ denotes holomorphic differentiation with
respect to the $j$th variable of the polarization.)

The function $q_{H,f}$ is well defined for $r^{-1}\leq|w|\leq r$ for all $f$ close enough to $f_0$,
and $q_{H,f}=(\d Q_H)\circ f$ on $\T$.

Let $P_+$ stand for the Riesz projection onto the non-negative Fourier modes. We define
\begin{equation}\label{def_IFT}
 \calF(H,f):=
 \left(P_+(f_0'q_{H,f}),\
 \frac{1}{2\pi i}\oint_\T q_{H,f}(w)f'(w)\,dw-1\right),
\end{equation}
where $P_+$ acts on the function $(f_0'q_{H,f})|_{\T}$.

We shall seek a solution to the vector equation
\begin{equation}\label{lem65_IFT}
 \calF(H,f)=(0,0).
\end{equation}

Before proceeding we pause to give a few remarks on the meaning of this basic pair of equations.

The first condition in \eqref{lem65_IFT} requires $q_{H,f}$ to extend holomorphically to
$\D_*$ and to vanish at infinity. The fixed factor $f_0'$ simplifies
the linearization without changing this condition, since both $f_0'$
and $1/f_0'$ have only nonpositive Fourier modes and a non-zero constant term.

Moreover, at $H=0$ the first condition  in \eqref{lem65_IFT} holds for $f=f_0$.
In order to see this, recall that $A_0=\d\check Q$ is holomorphic outside $S$,
is $z^{-1}+\bigO(z^{-2})$ at infinity by \eqref{eq:robin},
and agrees with $\d Q$ on $\d S$.
Thus $q_{0,f_0}=A_0\circ f_0$ on $\T$ and has only strictly
negative Fourier modes.
This explains the first condition in
\eqref{lem65_IFT}. Indeed, for the desired conformal map
$f$ we expect $q_{H,f}$ to agree on $\T$ with
$(\d\check Q_H)\circ f$, which is holomorphic in
the exterior and vanishes at infinity.

Next note that the second condition in  \eqref{lem65_IFT}  ensures that the prospective equilibrium measure $\mathbf 1_{E(f)}\Delta Q_H\,dA$ has total mass one.

Namely, since we have $q_{H,f}=(\d Q_H)\circ f$ on $\T$, a change of variables and Green's formula give
\begin{equation*}
\begin{aligned}
\frac{1}{2\pi i}\oint_{\mathbb T}
q_{H,f}(w)f'(w)\,dw
=\frac{1}{2\pi i}\oint_{\partial E(f)}
\partial Q_H(z)\,dz
=\int_{E(f)}\Delta Q_H\,dA.
\end{aligned}
\end{equation*}
In particular the second component of the map $ \calF$ is real, and the second condition in  \eqref{lem65_IFT}  is satisfied at $(H,f)=(0,f_0)$  as $\int_S\Delta Q\,dA=1$.

For this reason, we will sometimes refer to the second equation in \eqref{lem65_IFT} as the ``mass equation''.

\subsubsection*{Joint analyticity.}
All Banach spaces in the following proof are regarded over the real field. We claim that the map
$\calF$ is real-analytic near $(0,f_0)$ in
$\calH_\lambda\times X_r$, with values in $P_+\calA_r\times\R$.
To see this, we pick an element $f=f_0+g$ and consider the expansion
\begin{equation}\label{lem65_composition}
 q_{H,f_0+g}=\sum_{m,n=0}^\infty a_{mn}[H]\cdot g^m(g^*)^n,
\end{equation}
where the coefficient
$$
 a_{mn}[H](w)=\frac{1}{m!n!}
 \d_1^{m+1}\d_2^n(\mathsf Q-\mathsf H)\circ \big((f_0,f_0^*)(w)\big),\qquad (R^{-1}\le |w|\le R),
$$
depends affinely on $H$. Explicitly,
\begin{equation}\label{splitting}
a_{mn}[H]=a_{mn}[0]+A_{mn}H,\quad 
A_{mn}H:=-\frac 1 {m!n!}(\d_1^{m+1}\d_2^n \mathsf{H})\circ (f_0,f_0*).
\end{equation}

Moreover for $R^{-1}\leq |w|\leq R$, there is a constant $M$ such that
\begin{equation}\label{coest}
 |\, a_{mn}[H](w)\,|\leq C M^{m+n}(1+\|H\|_{\calH_\lambda}).
\end{equation}
This follows from a
Cauchy estimate on a suitable polydisc about
$(f_0(w),f_0^*(w))$.

Now consider the Laurent expansion
$$a_{mn}[H](w)=\sum_{k=-\infty}^\infty b_kw^k$$
where again $R^{-1}\le|w|\le R$.
By another application of Cauchy's formula, integrating over
 $|w|=R$ for $k\geq0$ and on $|w|=R^{-1}$ for $k<0$, we obtain
$$
 |\, b_k\,|
 \leq CM^{m+n}(1+\|H\|_{\calH_\lambda})R^{-|k|}.
$$
As $\calA_r$ is a Banach algebra and $\|g^*\|_r=\|g\|_r$,
we deduce for $M\|g\|_r<1$,
\begin{align*}
 \sum_{m,n=0}^\infty
 \|\,a_{mn}[H]\cdot g^m(g^*)^n\,\|_{\,r}
 \;\le\; \frac{C'(1+\|H\|_{\calH_\lambda})}
 {(1-M\|g\|_r)^2}.
\end{align*}
Thus \eqref{lem65_composition} converges absolutely in
$\calA_r$ for sufficiently small $\|g\|_r$.
Also, by decomposing $a_{mn}[H]$ into its constant and linear part as in  \eqref{splitting}, we recognize that each 
term in the series \eqref{lem65_composition} is a sum of two
continuous, real homogeneous
polynomials in $(H,g)$, of degrees $m+n$ and $m+n+1$,
respectively. Hence the series defines a real-analytic
map of $(H,g)$ in a neighbourhood of $(0,0)$.

\smallskip

The first component of $\calF$ is thus  real-analytic since
$f_0'\in\calA_r$ and $P_+$ is bounded on that space. The same holds for the second component since, although
differentiation is unbounded on $\calA_r$, the contour pairing involved
is continuous. Indeed,
$$
 \left|\frac{1}{2\pi i}\oint_\T q(w) f'(w)\,dw\right|
 =\left|\,\sum_{j=-\infty}^\infty j\hat f(j)\hat q(-j)\,\right|
 \leq \sup_{j\in\Z} \bigl\{|j|r^{-2|j|}\bigr\}\,\|f\|_{\,r}\|q\|_{\,r}.
$$
This proves the desired real-analyticity of $\calF$.

\subsubsection*{The linearization.}
We shall now differentiate the mapping $\calF$ in \eqref{def_IFT} with respect to $f$ and evaluate at $(0,f_0)$. The derivative $D_f\calF(0,f_0)$ is a bounded, real-linear map $X_r\to P_+\calA_r\times \R$; we shall compute its value at a general $g\in X_r$ of the form
$$
 g(w)=\alpha w+\sum_{j=0}^\infty b_jw^{-j}.
$$
where $\alpha\in\R$.

 For this we write, for $w\in\T$,
\begin{equation}\label{vel}
 \nu_0(w):=\nu(f_0(w))=\frac{wf_0'(w)}{|f_0'(w)|},
 \qquad v(w):=\re\bigl(g(w)\overline{\nu_0(w)}\bigr),
\end{equation}
where $\nu$ is the exterior unit normal on $\d S$.

Thus, by definition, $v(w)$ is the normal component corresponding to the variation $g$.

Now consider the real-valued function
$$
 \rho:=2(\Delta Q\circ f_0)\cdot |f_0'|\cdot v.
$$ 
We shall prove that the two
components of the derivative $D_f\calF(0,f_0)[g]$ encode
precisely the nonnegative Fourier coefficients of $\rho$.
Since $\rho$ is real-valued, these determine $\rho$
completely.

To show this we consider the variation $f=f_0+\tau g$ with $\tau$ real; we shall use dots to denote derivatives with respect to $\tau$. 
Since
$(f_0+\tau g)^*=f_0^*+\tau g^*$, the chain rule gives
\begin{align*}
 \dot q
 &:=\left.\frac{d}{d\tau}q_{0,f_0+\tau g}\right|_{\tau=0}=\d_{11}\mathsf Q\circ (f_0,f_0^*)\cdot g+
   \d_{12}\mathsf Q\circ (f_0,f_0^*)\cdot g^*.
\end{align*}
On $\T$ the mixed derivative equals $\Delta Q\circ f_0$.
To eliminate $\d_{11}\mathsf Q$ we recall the identity
\begin{equation}\label{acont}
 \d_1\mathsf Q\circ (f_0,f_0^*)(w)=A_0\circ f_0(w),\qquad (w\in\T),
\end{equation}
where $A_0=\d\check{Q}$ on $S_*$.

The left hand side of \eqref{acont} is holomorphic in a neighbourhood of $\T$ and its Laurent series
has only negative powers, since it agrees on $\T$ with the 
function $A_0\circ f_0$ which is holomorphic on $\D_*$ and vanishes at infinity. The left and right hand sides of \eqref{acont} are analytic continuations of each other
across $\T$, whence differentiation with respect to $w$ gives
$$
 (A_0\circ f_0)'=\d_{11}\mathsf Q\circ (f_0,f_0^*)\cdot f_0'
              +(\Delta Q\circ f_0)\cdot (f_0^*)',
$$
on $\T$.
Consequently,
$$
 f_0'\cdot \dot q=(A_0\circ f_0)'\cdot g+
  (\Delta Q\circ f_0)\cdot \bigl[f_0'g^*-(f_0^*)'g\bigr].
$$
The expression in square brackets determines the normal component $v(w)$.

Indeed, $(f_0^*)'(w)=-w^{-2}\overline{f_0'(w)}$ for $w\in \T$, whence
\begin{align*}
 w\cdot \bigl[f_0'g^*-(f_0^*)'g\bigr](w)
 &=wf_0'(w)\overline{ g(w)}+\overline{wf_0'(w)}g(w)\\
 &=2|f_0'(w)|\re(g\overline{\nu_0})(w)=2|f_0'(w)|\cdot v(w).
\end{align*}
We have shown that, for $w\in\T$,
$$
 f_0'(w)\cdot \dot q(w)=(A_0\circ f_0)'(w)\cdot g(w)+\frac{\rho(w)}{w}.
$$

In the first component of \eqref{def_IFT}, $P_+$ annihilates the term
$(A_0\circ f_0)'g$. Indeed, this product is holomorphic in the
exterior and is $\bigO(w^{-1})$ at infinity, since
$(A_0\circ f_0)'(w)=\bigO(w^{-2})$ and $g(w)=\bigO(w)$. 
In the second component, differentiating the additional
factor $f'$ contributes the term $(A_0\circ f_0)g'$.
The two terms involving $A_0$ then combine into the derivative
of $(A_0\circ f_0)g$. Since this function is single-valued near
$\T$, its derivative integrates to zero. Thus
\begin{align*}
 \frac{1}{2\pi i}\oint_\T
 \bigl(f_0'\dot q+(A_0\circ f_0)g'\bigr)\,dw
 &=\frac{1}{2\pi i}\oint_\T
 \left(\bigl((A_0\circ f_0)g\bigr)'+\frac{\rho}{w}\right)dw\\
 &=\hat\rho(0).
\end{align*}
We have shown the fundamental variational formula
\begin{equation}\label{lem65_derivative}
 D_f\calF(0,f_0)[g]=
 \left(P_+(\rho/w),\hat\rho(0)\right).
\end{equation}

\subsubsection*{Invertibility of the linearization.}
We now prove that \eqref{lem65_derivative} defines a real-linear
isomorphism from $X_r$ onto $P_+\calA_r\times\R$ by recovering
$g$ from an arbitrary element $(y,c)$ in the latter space.

We first recover $\rho$. The equation $P_+(\rho/w)=y$ gives the Fourier coefficients
$\hat\rho(k+1)=\hat y(k)$ for $k\geq0$. Since $\rho$ is real,
its negative coefficients are the conjugates of its positive ones,
and the mass equation gives $\hat\rho(0)=c$. Hence
$$
 \rho=c+w\cdot y+(w\cdot y)^*,\qquad \|\rho\|_r=|c|+2r\|y\|_r.
$$
Next we recover the normal component $v(w)$ in \eqref{vel} by dividing $\rho(w)$ by
$m:=2(\Delta Q\circ f_0)|f_0'|$. Both $m$ and $|f_0'|$ are strictly positive real-analytic
functions on $\T$. Hence, decreasing $r>1$ if necessary,
these functions and their reciprocals belong to
$\calA_r^\R$.
In particular, division by either function is bounded on $\calA_r^\R$.

It remains to recover $g(w)$ from its normal component $v(w)$.
For any solution $g\in X_r$, consider the quotient
$$
 B(w)=\frac{g(w)}{wf_0'(w)}.
$$
Since $f_0'$ never vanishes and $g(w)=\alpha w+\bigO(1)$ as $w\to\infty$,
$B(w)$ is holomorphic in $\D_*$ with $B(\infty)=\alpha/f_0'(\infty)\in\R$.
On $\T$,
$$
 \re B=\frac{\re(g\overline{\nu_0})}{|f_0'|}
      =\frac{v}{|f_0'|}=:V.
$$
Since $B$ has only nonpositive Fourier modes and
$\hat B(0)=B(\infty)$ is real, comparison of coefficients in
$2V=B+B^*$ gives
$$
 \hat B(0)=\hat V(0),\qquad
 \hat B(-k)=2\hat V(-k)\quad(k\ge 1).
$$
It follows that
\begin{equation}\label{inv1}
 g(w)=wf_0'(w)\left(\hat V(0)+2\sum_{k=1}^\infty\hat V(-k)w^{-k}\right).
\end{equation}
Conversely, the expression in parentheses has real part $V$ on
$\T$ and a real constant term. Since $f_0'$ has only nonpositive
modes and $f_0'(\infty)>0$, \eqref{inv1} defines an element of
$X_r$ with the prescribed normal component $v(w)$. Finally, the Fourier
projections and the multipliers in this construction are bounded
on $\calA_r$, so
$$
 \|g\|_r\leq C\|V\|_r\leq C'\bigl(\|y\|_r+|c|\bigr).
$$
This proves the asserted isomorphism.

At this stage the real-analytic implicit function theorem
\cite[Theorem~15.3(a)]{Deimling} (see also \cite{KP}) gives a
unique solution $f_H$ near $f_0$ of \eqref{lem65_IFT}, depending
real-analytically in $X_r$ on $H$ near zero in $\calH_\lambda$.

\subsubsection*{Identification of the droplet.}
Put $E_H=E(f_H)$ and $q_H=q_{H,f_H}$. 
The implicit function theorem gives $f_H\to f_0$ in $\calA_r$ as $H\to 0$ in $\calH_\lambda$.

The equation \eqref{lem65_IFT} implies that $q_{H,f_H}(w)f_H'(w)$ has only
strictly negative Fourier modes
and that its coefficient of $w_{-1}$ is $1$.
Hence
$$
 q_H(w)f_H'(w)=w^{-1}+\sum_{j=2}^\infty b_j(H)w^{-j}.
$$
The series converges in a neighbourhood of $\T$. 

We now define a harmonic function
$V_H$ on $(E_H)_*$ by
\begin{equation}\label{harmterm}
 V_H(f_H(w))=2\log|w|+c_H+
  2\re\sum_{j=2}^\infty \frac{b_j(H)}{1-j}w^{1-j},\qquad |w|\geq1,
\end{equation}
where $c_H$ is a real constant.
Then $(\d V_H)\circ f_H=q_H$, so $\nabla V_H=\nabla Q_H$ on
$\d E_H$. The boundary is connected, and we can select the constant
$c_H$ so that $V_H=Q_H$ there. In particular $V_0=\check Q$ in the
exterior of $S$, by the identity $q_{0,f_0}=A_0\circ f_0$.

To compare $V_H$ with $Q_H$ in the exterior, put
$$
 W_H(w)=(Q_H-V_H)(f_H(w)),\qquad |w|\geq1.
$$
As $H\to 0$ in $\calH_\lambda$ 
we have $W_H\to W_0$ with convergence in the $C^2$-norm over an exterior neighbourhood of $\T$.
Indeed, $q_H$ and $f_H$ converge in $\calA_r$, and so do
all their derivatives on a slightly smaller closed annulus. This proves that \eqref{harmterm} converges in the $C^2$-norm on an exterior neighbourhood of $\T$ as $H\to 0$ in $\calH_\lambda$.

On $\T$ both $W_H$ and its gradient vanish. Hence, writing
$w=se^{i\theta}$ and passing to polar coordinates, we obtain
\begin{align*}
 \left.\frac{\d^2}{\d s^2}W_H(se^{i\theta})\right|_{s=1}
 &=4\Delta W_H(e^{i\theta})\\
 &=4|f_H'(e^{i\theta})|^2
   \Delta Q_H(f_H(e^{i\theta})),
\end{align*}
where the last equality follows from the conformality of
$f_H$ and the harmonicity of $V_H$.
The right hand side is bounded below by a positive constant for $H$ small enough. The above $C^2$-convergence therefore gives $W_H>0$ for $1<|w|\leq1+d$ with a
fixed $d>0$, provided that $\|H\|_{\calH_\lambda}$ is small enough. 

For $1+d\leq|w|\leq L$ where $L$ is fixed, we have $W_0>0$
because $S=S^*$. The same holds for small $H$ by compactness and
joint lower semicontinuity of $W_H(w)$ in $(H,w)$. Finally,
$|f_H(w)|\asymp|w|$ and $V_H(f_H(w))=2\log|w|+\bigO(1)$ 
as $w\to\infty$, where the implied constants are uniform for small enough $\|H\|_{\calH_\lambda}$. Since $H$ is bounded uniformly, we infer that
$W_H>0$ for $|w|\geq L$ with $L$ large and independent of $H$.

Extend $V_H$ to $E_H$ by setting it equal to $Q_H$ there.
Since the gradients match, its distributional Laplacian is an absolutely continuous measure. Now write
$$
 d\mu_H=\1_{E_H}\Delta Q_H\,dA.
$$
This is a probability measure by the mass condition, i.e., the second component of \eqref{lem65_IFT}.
Further, the support of $\mu_H$ equals
$E_H$ since $\Delta Q_H>0$ there for small $H$. Now $V_H+2U^{\mu_H}$
is harmonic on $\C$ and bounded at infinity, hence constant.
It follows that $Q_H+2U^{\mu_H}$ equals this constant on $E_H$ and
is strictly larger outside. The characterization of the equilibrium measure by the Frostman (or Euler-Lagrange) variational inequalities
\cite[Theorem~I.3.3]{ST}, with weight $e^{-Q_H/2}$, gives
$\mu_H=\sigma[Q_H]$. We have shown that $E_H=S[Q_H]$ and $f_H=\psi_H$.

\subsubsection*{Proof of Theorem \ref{hand}.}
To express $f_H(\T)$ as a normal graph, we solve simultaneously
for a change of angle $\alpha=\alpha_H(w)$ and a displacement $u=u_H(w)$ in the ansatz
\begin{equation}\label{ansatz}
 f_H\bigl(w e^{i\alpha_H(w)}\bigr)-f_0(w)-u_H(w)\nu_0(w)=0,\qquad w\in\T .
\end{equation}

To accomplish this we choose $1<s<r$ and take $\alpha,u\in\calA_s^\R$. The left hand side
is real-analytic in $(H,\alpha,u)$ near zero with values in $\calA_s$.
Indeed, for $f\in\calA_r$ the series
$$
 f\bigl(w e^{i\alpha(w)}\bigr)
   =\sum_{k\in\Z}\hat f(k) w^k e^{ik\alpha(w)}
$$
converges normally for bounded $\|f\|_r$ and $\|\alpha\|_s\leq b$
provided $s e^b<r$. Indeed, even for complex $\alpha$ the $k$th term has norm
at most $\|f\|_r(se^b/r)^{|k|}$. Thus the substitution is holomorphic in
$(f,\alpha)$ for $\|\alpha\|_s<b$. Restricting to real $\alpha$
and substituting $f=f_H$ proves the assertion.

At $(H,\alpha,u)=(0,0,0)$ the derivative in $(\alpha,u)$ is
$$
 (a,v)\mapsto iw f_0'a-\nu_0 v
  =\nu_0\bigl(i|f_0'|a-v\bigr).
$$
This is a real-linear isomorphism onto $\calA_s$, since multiplication
by $\bar{\nu}_0$ followed by taking real and imaginary parts
recovers $-v$ and $|f_0'|a$. The implicit function theorem gives
a real-analytic map $H\mapsto(\alpha_H,u_H)$ into
$\calA_s^\R\times\calA_s^\R$.
For $H$ small, the change of angle is a diffeomorphism of $\T$.
The resulting graph lies in a fixed
tubular neighbourhood of $\d S$, so each normal segment there meets it
exactly once. This is the intersection closest to the original point.

Taking $s$ as the radius in the statement, we obtain the
asserted real analyticity of $\calG$. Its Taylor expansion
at zero, evaluated at $th$, gives the two series in the
statement. By real analyticity, after decreasing $\eps$
if necessary, we have
$$
 \sum_{j\geq1}\eps^j
 \sup
 \bigl\{\|P_j(h)\|_s+\|R_j(h)\|_s\,;\, \|h\|_{\calH_\lambda}\leq1 \bigr\}<\infty.
$$
The asserted uniformity now follows by homogeneity. Our proof of Theorem \ref{hand} is complete. q.e.d.

\subsubsection*{Proof of Theorem~\ref{hand_simple}.}
Given $h$, choose $\lambda>0$ such that $h\in\calH_\lambda$
and take $\eta>0$ with $\eta\cdot \|h\|_{\calH_\lambda}<\eps$.
Since $\psi_0$ extends conformally across $\T$, there is
a neighbourhood $U$ of $\d S$ on which $\psi_0^{-1}$ is
holomorphic and takes values in the annulus
$s^{-1}<|w|<s$. Hence, by \eqref{mp}, the Taylor
coefficients of the displacement,
$$
 a_j=P_j(h)\circ\psi_0^{-1},
$$
extend holomorphically to $U$ and satisfy
$\|a_j\|_{H^\infty(U)}\leq\|P_j(h)\|_s$.
Since \eqref{mp} converges in $\calA_s$ at $t=\eta$,
we obtain, for every $0<\eta'<\eta$,
$$
 \sum_{j=1}^\infty(\eta')^j\|a_j\|_{H^\infty(U)}
 \leq\sum_{j=1}^\infty(\eta')^j\|P_j(h)\|_s<\infty.
$$
This proves the desired uniform convergence and joint
holomorphicity in $(t,z)$. q.e.d.

\section{The Neumann jump formula}\label{pertu}

We now prove Theorem \ref{nds} by an argument
 based on Theorem \ref{hand} and its proof. To identify the first-order coefficient $P_1(h)$
in \eqref{mp}, we use the linearization
\eqref{lem65_derivative} obtained in the proof of
Theorem~\ref{hand}. In general, we retain the notation of
Section~\ref{analyticdep}.

Choose $\lambda>0$ such that $h\in\calH_\lambda$ and put
$$
 g=\left.\frac{d}{dt}f_{th}\right|_{t=0},\qquad
 v=\re(g\overline{\nu_0}),\qquad
 \rho=2(\Delta Q\circ f_0)|f_0'|v,
$$
where $f_0=\psi_0$ and $\nu_0(w)=\nu(f_0(w))=wf_0'(w)/|f_0'(w)|$
on $\T$. We first determine the normal component $v$ of the
variation $g$.

Recall the vector function $\calF(H,f)$ in \eqref{def_IFT}.
Differentiating with respect to $t$ in the relation $\calF(th,f_{th})=(0,0)$ and evaluating at $t=0$ gives
$$
 D_f\calF(0,f_0)[g]=-D_H\calF(0,f_0)[h].
$$
To compute the right-hand side, keep $f_0$ fixed and note that
$q_{th,f_0}=(\d Q-t\d h)\circ f_0$ on $\T$. Thus with
$$
 b(w):=wf_0'(w)\,(\d h)(f_0(w)),
$$
we obtain from \eqref{def_IFT} and \eqref{lem65_derivative}
$$
 \left(P_+(\rho/w),\hat\rho(0)\right)
 =\left(P_+(b/w),\frac{1}{2\pi i}\oint_\T
             \frac{b(w)}{w}\,dw\right)
 =\left(P_+(b/w),\hat b(0)\right).
$$
Hence $\rho-b$ has only strictly negative Fourier modes.
Indeed, the first component gives
$\hat\rho(k+1)=\hat b(k+1)$ for $k\geq0$, while the mass
equation gives $\hat\rho(0)=\hat b(0)$.

We now use the Poisson modification $h^S(z)$ to replace $b$ by
a real-valued function with the same nonnegative Fourier modes.
Since $h^S(z)$ is harmonic and bounded in the exterior of $S$, $\d h^S(z)$ is holomorphic there and is $\bigO(z^{-2})$
as $z\to\infty$. Interpreting the boundary values of $\d h^S(z)$ from the exterior, we see that the function
$$
 b_S(w):=wf_0'(w)\cdot (\d h^S)(f_0(w))
$$
is holomorphic for $|w|>1$ and vanishes at infinity. Thus $b_S(w)$
has only strictly negative Fourier modes on $\T$.

On the other hand, $(h-h^S)$ vanishes identically on $\d S$, so by \eqref{recf}, we have for $w\in \d S$
$$
 2\nu(w)\d(h-h^S)(w)
 =(\d_\ttn-i\d_\tts)(h-h^S)(w)
 =\d_\ttn(h-h^S)(w).
$$
Since $wf_0'(w)=|f_0'(w)|\nu_0(w)$ for $w\in \T$, we conclude that
$$
 (b-b_S)(w)=\frac{|f_0'(w)|}{2}\,
      \d_\ttn(h-h^S)(f_0(w)).
$$
In particular, $\rho-(b-b_S)$ is real-valued and 
$$\hat{\rho}(k)=\hat{b}(k)=(\widehat{b-b_S})(k),\qquad k\ge 0,$$
i.e., $\rho-(b-b_S)$
has only
strictly negative Fourier modes. 

As the negative Fourier coefficients
of a real function are the conjugates of the positive ones,
we obtain $\rho=b-b_S$ identically. Dividing through by $2(\Delta Q\circ f_0)|f_0'|$
gives that the normal component $v$ is given by
\begin{equation}\label{ncomp}
 v(w)=\left(\frac{\d_\ttn(h-h^S)}{4\Delta Q}\right)\circ f_0(w)
\end{equation}
for $w\in\T$.

Finally, we  
set $H=th$ in \eqref{ansatz} and obtain
\begin{equation}\label{sponk} 
 f_{th}\bigl(we^{i\alpha_{th}(w)}\bigr)
 =f_0(w)+u_{th}(w)\nu_0(w)
\end{equation}
where $u_{th}$ is related to the normal displacement $\delta_t h$ by
\begin{equation}\label{alt}u_{th}(w)=(\delta_t h)\circ f_0(w),\qquad (w\in\T).\end{equation}

We differentiate through in \eqref{sponk} with respect to $t$ and evaluate at $t=0$. Using that $\alpha_0=u_0=0$ we infer that
$$
 g+iwf_0'\dot\alpha_0=\dot u_0\nu_0,
$$
where the dots denote differentiation with respect to $t$. 
Since $iwf_0'=i|f_0'|\nu_0$ and $\dot\alpha_0$ is real,
taking the normal component gives $\dot u_0=v$. In view of \eqref{alt}, this gives the first coefficient $P_1(h)$ in
\eqref{mp}. Indeed,
since 
the norm in $\calA_r$ controls the uniform norm, we obtain,
uniformly on $\d S$,
$$
 \delta_t h(z)=t\,\frac{\d_\ttn(h-h^S)(z)}{4\Delta Q(z)}
               +\bigO(t^2),\qquad t\to0.
$$
This proves Theorem~\ref{nds}. q.e.d.

\section{Perturbed potentials} \label{wa2}
We now prove Theorem \ref{mth2}. Thus fix a suitable real-valued function $h$ and consider the potential
$$\tilde{Q}=Q-h/n.$$
We begin by proving Theorem \ref{tahm3}, which will serve as a main tool.

\begin{proof}[Proof of Theorem \ref{tahm3}] We shall adapt arguments in \cite{AKS,AC0}. First assume that $f$ is real-valued and write
$$\tilde{F}_n(t)=\log\tilde{\E}_n(\exp(t\fluct_n f)),\qquad (t\in\R).$$
We have
$$\tilde{F}_n'(t)=\tilde{\E}_{n,h+tf}(\fluct_n f)$$
where $\tilde{\E}_{n,h+tf}$ denotes the expectation with respect to the doubly perturbed potential
$$\tilde{Q}_{h+tf}:=Q-(h+tf)/n.$$
By the expectation formula from \cite[Theorem 6.4]{AKS} (cf.~\cite{AHM,AC0}) we have for $|t|\le \log n$ that
$$\tilde{\E}_{n,h+tf}(\fluct_n f)-\E_n(\fluct_n f)=\int_\C \dbar (h+tf)^S\cdot \d f^S\,dA+\bigO(n^{-\beta}).$$
By integration, we obtain
\begin{equation}\label{th2}
\begin{aligned}\tilde{F}_n(t)&=\int_0^t \big[\rho_{\frac 1 2}(f)+\int_\C \dbar h^S\cdot \d f^S\,dA\\
&\qquad\qquad\qquad+s\int_\C \dbar f^S\cdot \d f^S\,dA+\bigO(n^{-\beta})\big]\, ds\\
&=t\big[\rho_{\frac 1 2}(f)+\int_\C \dbar h^S\cdot \d f^S\,dA\big]+\frac {t^2} 2\int_\C \dbar f^S\cdot \d f^S\,dA\\
&\qquad \qquad+\bigO(n^{-\beta}\log n).\end{aligned}
\end{equation}

In order to bound the truncated correlations $\tilde{C}_n(\tr_n f)$ we require control of the fourth derivative $\tilde{F}_n^{(4)}$, which is deduced by keeping track of the dependence on $h$ in
\cite[Lemma~3.1 and Theorem~3.2]{AHM}. 
More precisely, the function
$$B(\zeta):=\exp\{h(w+\zeta)-h(w)-\bar\zeta\,\dbar h(w)\}$$
satisfies $B=\bigO(1)$ and $\dbar B=\bigO(|\zeta|)$ uniformly; cf. e.g. \cite[Lemma A.2]{AHM} and its proof.

Now write 
$v=\|f^S\|_\nabla^2$.
Integrating $\tilde F_n'(s)$ by means of
\eqref{th2} with a slightly smaller $\beta>0$, we obtain, uniformly for $|s|\lesssim 1$,
\begin{equation}\label{th22}
 \tilde F_n(s)=s\tilde\rho_{\frac12}(f)+\tfrac12s^2v+\bigO(n^{-\beta}).
\end{equation}
Thus $\tilde\E_n \exp(|\fluct_n f|)=\bigO(1)$; this is enough to ensure that the first four derivatives
of $e^{\,\tilde F_n}$ are uniformly bounded on $|s|\lesssim 1$. By
Jensen's inequality and \eqref{th22} we infer that $e^{\,\tilde F_n}\geq c>0$, whence $\tilde F_n^{(4)}=\bigO(1)$. With $d=n^{-\beta/4}$ we now obtain
\begin{align*}
 \tilde C_n(\tr_n f)
 &=\frac{\tilde F_n(d)+\tilde F_n(-d)-2\tilde F_n(0)}{d^2}+\bigO(d^2)\\
 &=v+\bigO(n^{-\beta/2}).
\end{align*}
Together with \eqref{th2} at $s=0$, this proves both assertions
for real $f$, by replacing $\beta/2$ by $\beta$. 
The complex-valued case follows by the polarization device in Lemma \ref{enkel}.
\end{proof}

The Ward identity takes the familiar form
$$\tilde{\E}_n[\tilde{W}_n(\psi)]=0$$
where
\begin{equation}\label{twn}\begin{aligned}\tilde{W}_n(\psi)&=\frac 1 2\sum_{i\ne j}\frac {\psi(z_i)-\psi(z_j)}{z_i-z_j}-n\sum_{j=1}^n \psi(z_j)\d Q(z_j)\\
&+\sum_{j=1}^n\psi(z_j)\d h (z_j)+\sum_{j=1}^n \d \psi(z_j).
\end{aligned}\end{equation}

We now turn to the proof of Theorem \ref{mth2}.
As before, fixing $p\in\C\setminus S$ and taking $\psi=k_p$, we deduce the perturbed holomorphic Ward identity in the form 
\begin{equation}\begin{aligned}\frac 1 2\tilde{\E}_n((\tr_n k_p)^2)-\frac 1 2 \d_p\tilde{\E}_n(\tr_n k_p)&-n\tilde{\E}_n(\tr_n(k_p\cdot \d Q))+\tr_n(k_p\cdot\d h)\\
&\qquad\qquad \qquad=\bigO(n^{-\beta}),
\end{aligned}
\end{equation}
where the $\calO$-constant depends only on the distance from $p$ to the droplet.

We claim that there is a constant
$\beta>0$ such that,
\begin{equation}\label{claim2}\tilde C_n(\tr_n k_p)
   =\frac16\{w;p\}+\bigO(n^{-\beta}).
\end{equation}

Indeed, Theorem~\ref{tahm3}, applied directly to the perturbed ensemble with the original fixed droplet $S$, gives
$$\tilde C_n(\tr_n k_p)=\int_\C\dbar k_p^S\cdot\d k_p^S\,dA+\bigO(n^{-\alpha})=\tfrac16\{w;p\}+\bigO(n^{-\beta}),$$
where the last equality is deduced as in the proof of Lemma~\ref{vaba}, and where $\beta>0$ has been decreased if necessary. 

Consequently the perturbed Ward identity
\eqref{twn} implies
\begin{equation}
\begin{aligned}\label{pert-wd}
 &(\tilde{\E}_n\tr_n k_p)^2
 -\d_p\tilde{\E}_n(\tr_n k_p)
 -2n\tilde{\E}_n\tr_n(k_p\cdot\d Q)\\
 &\hspace{20mm}
 +2\tilde{\E}_n\tr_n(k_p\cdot\d h)
 +\frac16\{w;p\}=\bigO(n^{-\beta}).
\end{aligned}
\end{equation}
Here and below all error bounds are uniform for $p\in K$.

We next record two identities for the coefficients in
\eqref{pert-wd}. By Theorem~\ref{tahm3}, the exterior analyticity
of $L_p^S$ (Lemma~\ref{sprop}), and
$\dbar L_p=-2k_p\Delta Q$ on $S$,
\begin{align}\label{pert-half-proof}
\tilde\rho_{\frac12}(L_p)-\rho_{\frac12}(L_p)
 &=\int_\C\dbar L_p^S\cdot\d h^S\,dA
   =-2\int_S k_p\Delta Q\,\d h\,dA
   =-2\rho_0(k_p\cdot\d h).
\end{align}
This proves \eqref{sku2} in view of \eqref{sku1}.
Likewise, Green's formula for the logarithmic kernel gives
$$\int_\C\dbar\ell_p^S\cdot\d h^S\,dA
  =h^S(p)-h^S(\infty).$$
Indeed, in the exterior we have
$\hat\ell_p-\ell_p^S=2G(\cdot,p)-2G(\cdot,\infty)$, and
since $k_p=-\d_p\ell_p$ near $S$,
we can differentiate the last identity to obtain
\begin{align}\label{pert-b}
b(p):=\tilde\rho_{\frac12}(k_p)
 &=\rho_{\frac12}(k_p)-\d h^S(p)
   =\d(\chi^S-h^S)(p).
\end{align}

To extract the constant term in \eqref{pert-wd} we define
\begin{equation*}\begin{aligned}a(p)&:=\rho_0(k_p)=\d\check Q(p);\\
\tilde{\rho}_*(f)&:=n\big[\tilde{\E}_n(\tr_n f)
       -n\rho_0(f)-\tilde\rho_{\frac12}(f)\big].\end{aligned}\end{equation*}
By Theorem~\ref{tahm3}, using the derivative bounds in terms of $\dist(p;S)$ for our choice of extensions $k_p$, we deduce that
$$\tilde{\rho}_*(k_p)=\bigO(n^{1-\beta}),\qquad
  \tilde{\rho}_*(k_p\cdot\d h)=\bigO(n^{1-\beta}).$$
These bounds also hold on a slightly larger compact subset of
$\C\setminus S$ whence a Cauchy estimate yields
$$\d_p\tilde{\rho}_*(k_p)=\bigO(n^{1-\beta}).$$

The coefficients of $n^2$ and $n$ that arise on substituting
$$\tilde{\E}_n(\tr_n f)
 =n\rho_0(f)+\tilde\rho_{\frac12}(f)+n^{-1}\tilde{\rho}_*(f)$$
into \eqref{pert-wd} vanish identically. Indeed,
by Lemma~\ref{loopid} and \eqref{sku1},
$$a^2-2\rho_0(k_p\cdot\d Q)=0,$$
while \eqref{pert-half-proof}, \eqref{sku1}, and
$\tilde\rho_{\frac12}(L_p)
  =2a\tilde\rho_{\frac12}(k_p)
    -2\tilde\rho_{\frac12}(k_p\cdot\d Q)$
give
$$2ab-\d_p a-2\tilde\rho_{\frac12}(k_p\cdot\d Q)
       +2\rho_0(k_p\cdot\d h)=0.$$
By linearity and the definition of $L_p$ we also have
$$\tilde{\rho}_*(L_p)=2a\tilde{\rho}_*(k_p)-2\tilde{\rho}_*(k_p\cdot\d Q).$$
The remaining terms in \eqref{pert-wd} therefore yield
\begin{align}\label{pert-constant}
\tilde{\rho}_*(L_p)+\frac16\{w;p\}+b(p)^2-\d_p b(p)
  +2\tilde\rho_{\frac12}(k_p\cdot\d h)
   =\bigO(n^{-\beta}),
\end{align}
where $\beta>0$. In fact, the terms omitted in deriving
\eqref{pert-constant} are bounded by a constant times
$$n^{-1}|b\tilde{\rho}_*(k_p)|+n^{-2}|\tilde{\rho}_*(k_p)|^2
 +n^{-1}|\d_p\tilde{\rho}_*(k_p)|
 +n^{-1}|\tilde{\rho}_*(k_p\cdot\d h)|,$$
which is $\bigO(n^{-\beta})$ by the preceding estimates.
Inserting \eqref{pert-b} into \eqref{pert-constant} proves
\eqref{pert-one} and \eqref{pert-expansion}. Since the compact subset $K$ was arbitrary,
the asserted local uniformity in $p$ follows. q.e.d.

\end{document}